\documentclass[11pt]{amsart}
\usepackage{amsmath,amssymb,mathtools,amsthm}
\usepackage[margin=1.15in]{geometry}
\usepackage{tikz}
\usepackage{xcolor}
\usepackage[colorlinks=true,linkcolor=blue,citecolor=blue,urlcolor=blue]{hyperref}

\theoremstyle{plain}
\newtheorem{theorem}{Theorem}[section]
\newtheorem{proposition}[theorem]{Proposition}
\newtheorem{lemma}[theorem]{Lemma}
\newtheorem{corollary}[theorem]{Corollary}

\theoremstyle{definition}

\theoremstyle{remark}
\newtheorem{remark}[theorem]{Remark}
\newcommand{\PP}{\mathbb{P}}
\newcommand{\CC}{\mathbb{C}}

\newcommand{\Supp}{\operatorname{Supp}}

 \newcommand{\init}{\operatorname{in}}

\title[The  Nochka-Cartan theorem for divisors on projective varieties]
{The Nochka-Cartan theorem  for divisors on projective varieties}
\author{Min Ru}
\address{
 Department  of Mathematics\newline
\indent University of Houston\newline
\indent Houston,  TX 77204, U.S.A.} 
\email{mru2@central.uh.edu}
\author{Zhe Wang}
\address{
 Department  of Mathematics\newline
\indent University of Houston\newline
\indent Houston,  TX 77204, U.S.A.} 
\email{zwang224@cougarnet.uh.edu}
\thanks{2020\ {\it Mathematics Subject Classification}: Primary 32H30 and 11J97; Secondary 32Q45, 30D35, 11G50, 14G40}
\thanks{The research of Min Ru is supported in part by Simons Foundations grant award \#531604 and \#521604}
\thanks{ORCID number for Min Ru:  0000-0002-3938-5919}
\thanks{ORCID number for Zhe Wang: 0009-0007-8197-0947}

\date{}\begin{document}
\begin{abstract}
It has been a long-standing open problem  to establish the  Nochka–Cartan type Second Main Theorem for algebraically nondegenerate holomorphic curves in projective varieties intersecting ample divisors in $m$-subgeneral
position.    This paper gives an affirmative answer with the sharp bound $2m-n+1$,  where $n$ is the dimension of the variety. The corresponding arithmetic inequality is also obtained. The proof uses
monomial filtrations, a rank estimate for increments of Hilbert weights, and a convexity argument. 

\end{abstract}

\maketitle

\section{Introduction and Main Results}

In 1933, when H. Cartan \cite{Cartan} established his Second Main Theorem for linearly non-degenerate holomorphic curves in ${\Bbb P^n({\Bbb C})}$ intersecting hyperplanes in general position, he raised a conjecture about the hyperplanes in $m$-subgeneral position, known as Cartan's conjecture.  Fifty years later, in 1983, E.I.  Nochka \cite{Nochka} successfully  solved the  conjecture by using the Nochka weights. 
The Cartan--Nochka theorem states that, for hyperplanes $H_1, \dots, H_q$ in $m$-subgeneral position in $\PP^n(\CC)$ (with $m \ge n$), any linearly nondegenerate holomorphic curve $f \colon \CC \to \PP^n(\CC)$ satisfies, for every $\epsilon>0$, 
\[
\sum_{j=1}^q m_f(r, H_j) \le_{\mathrm{exc}} (2m - n + 1 + \epsilon) T_f(r) + O(1),
\]
where $\le_{\mathrm{exc}}$ indicates that the inequality holds outside a set of radii $r > 0$ of finite Lebesgue measure.  For notations, see \cite{RuBook}, \cite{Vojta}. Its arithmetic counterpart, the Ru--Wong subspace Theorem, establishes the corresponding Diophantine inequality for rational points outside a proper Zariski closed subset \cite{RuWong}. 

\bigskip 
It has been a long-standing problem to extend the result to algebraically  non-degenerate holomorphic curves in  a general projective variety $X$ intersecting ample divisors in $m$-subgeneral position. So far only partial results were obtained (see \cite{Quang}, \cite{HeRu}, \cite{HeierLevin2}, \cite{RuWang}).   This paper gives an affirmative answer with the sharp bound.

\bigskip In the case when the  divisors are  in general position (i.e. $m=n$), the first named author’s Second Main Theorem \cite{Ru2004} gives the bound $(n+1)$ for algebraically
nondegenerate holomorphic curves in ${\Bbb P^n({\Bbb C})}$. The arithmetic result was obtained by Corvaja and Zannier
\cite{CZ}.  Later, the same author \cite{Ru2009} extended the result to the divisors $D_1, \dots, D_q$ on a general projective variety $X$, under the assumption that $D_j \sim d_j A$, i.e. $D_j$ and $d_jA$ are linearly equivalent on $X$. 
For the arithmetic result, see \cite{EF2}, \cite{EF3}. Heier-Levin \cite{HeierLevin1} later  removed the $D_j \sim d_j A$ assumption by incorporating the Seshadri constants $\epsilon_{D_j}(A)$ in the statement. 

\bigskip In a recent  manuscript by the authors \cite{RuWang}, a new and simpler proof of  Nochka's theorem for hyperplanes without using Nochka's weights was obtained. In that setting, the rank function of a family of linear forms
is submodular. However, the corresponding intersection-codimension function on a general projective
variety need not be submodular. In this paper, we replace that argument by an estimate for increments of Hilbert weights. The initial reduction to coordinate hyperplanes follows the filtration
approach to the Evertse–Ferretti theorem and the theorem of the first named author (see \cite{RuBook}).

\bigskip Throughout this paper, let $X$ be a projective variety of dimension $n \ge 1$ defined over a field $k$, where either $k = \CC$ (the analytic setting) or $k = K$ is a number field (the arithmetic setting). For notations, see \cite{RuBook}, \cite{Vojta}.
Let $D_1, \dots, D_q$ be Cartier divisors of $X$ defined over $k$, where repetitions are permitted ($D_i = D_j$ for $i \neq j$ is allowed). For any index subset $I \subseteq \{1, \dots, q\}$, define
\[
r(I) = n - \dim \bigcap_{i \in I} \Supp D_i,
\]
with the conventions $\bigcap_{i\in\emptyset}\Supp D_i = X$ and $\dim \emptyset = -1$. In particular, $r(\emptyset) = 0$, and $r(I) = n+1$ whenever $\bigcap_{i\in I}\Supp D_i = \emptyset$.
Let $m \ge n$ be an integer.  $D_1, \dots, D_q$ is said to be in \emph{$m$-subgeneral position} on $X$ if
\begin{equation}\label{eq:subgeneral}
|I| \le r(I) + m - n \quad \text{whenever } \bigcap_{i\in I}\Supp D_i \neq \emptyset.
\end{equation}
Equivalently, $\dim\bigcap_{i\in I}\Supp D_i \le m - |I|$ for every nonempty subset $I$ with $1 \le |I| \le m + 1$.

\bigskip The following is the main result of this paper.
\begin{theorem}\label{thm:stage1}
Let $X$ be a projective variety of dimension $n \ge 1$ defined over $k$, let $A$ be an ample Cartier divisor on $X$, and let $D_1, \dots, D_q$ be effective Cartier divisors on $X$ in $m$-subgeneral position such that $D_j \sim d_j A$ for positive integers $d_1, \dots, d_q$. Fix $\epsilon > 0$.
\begin{enumerate}
    \item If $k = \CC$ and $f \colon \CC \to X$ is a holomorphic curve with Zariski dense image, then
    \[
    \sum_{j=1}^q \frac{1}{d_j} m_f(r, D_j) \le_{\mathrm{exc}} (2m - n + 1 + \epsilon) T_{f, A}(r) + O(1).
    \]
    \item If $k = K$ is a number field and $S \subset M_K$ is a finite set of places, then there exists a proper Zariski closed subset $Z \subsetneq X$ such that for all $P \in X(K) \setminus Z$,
    \[
    \sum_{j=1}^q \frac{1}{d_j} \sum_{v\in S} \lambda_{D_j, v}(P) \le (2m - n + 1 + \epsilon) h_A(P) + O(1).
    \]
\end{enumerate}
\end{theorem}
Note that, by taking $m=n$, we recover the result of the first author in \cite{Ru2009}.  By taking $m=\dim X$ and $n=\dim\left(\overline{f({\Bbb C})}^{\text{Zar}}\right)$, it yields the Second Main Theorem for non-constant holomorphic map $f: {\Bbb C}\rightarrow X$ by Eremenko-Sodin \cite{ES}. 

\bigskip
The  assumption that  $D_j \sim d_j A$ can be removed by incorporating the Seshadri constants $\epsilon_{D_j}(A)$, as well as the divisors can be replaced by subschemes in the statement, following the observation by  Heier-Levin \cite{HeierLevin1}.  We state the result below. We will omit the proof in this paper.
 The proof follows directly by combining our proof of the  ``$D_j \sim d_j A$" case with  the method by  Heier-Levin \cite{HeierLevin1} and 
\cite{HeRu}.

\begin{theorem}\label{thm:stage3}
Let $X$ be a  projective variety of dimension $n \ge 1$ defined over $k$, let $A$ be an ample Cartier divisor on $X$, and let $Y_1, \dots, Y_q$ be nonempty proper closed subschemes of $X$ in $m$-subgeneral position. Let $\epsilon_{Y_j}(A)$ be the Seshadri constant of $Y_j$ with respect to $A$. Fix $\epsilon > 0$.
\begin{enumerate}
    \item If $k = \CC$ and $f \colon \CC \to X$ is a holomorphic curve with Zariski dense image, then
    \[
    \sum_{j=1}^q \epsilon_{Y_j}(A) m_f(r, Y_j) \le_{\mathrm{exc}} (2m - n + 1 + \epsilon) T_{f, A}(r) + O(1).
    \]
    \item If $k = K$ is a number field and $S \subset M_K$ is a finite set of places, then there exists a proper Zariski closed subset $Z \subsetneq X$ such that for all $P \in X(K) \setminus Z$,
    \[
    \sum_{j=1}^q \sum_{v\in S} \epsilon_{Y_j}(A)\lambda_{Y_j, v}(P)\le (2m - n + 1 + \epsilon) h_A(P) + O(1).
    \]
  \end{enumerate}
\end{theorem}

\section{The key Proposition} 
In this section, we prove the key Proposition below  which is the central result needed to prove our sharp Cartan-Nochka theorem. The key Proposition is similar to Lemma 4.4 in \cite{RuWang}.

\subsection{Reduction to  the case of coordinate hyperplanes}

In this subsection, we first reduce the proof of Theorem~\ref{thm:stage1} to the case of coordinate hyperplanes.  
 Note that, if \(q\le m\), both assertions of Theorem~\ref{thm:stage1} follow from the First Main Theorem and the corresponding height inequality, respectively, since \(D_i\sim d_iA\) and \(q\le 2m-n+1\). We may therefore assume that \(q\ge m+1\). Choose a sufficiently large common multiple $d$ of $d_1,\ldots,d_q$
such that $D=dA$ is very ample. Replacing $D_i$ by $(d/d_i)D_i$
preserves the supports and the subgeneral position condition, so by
functoriality and additivity of Weil functions and characteristic
functions, it is enough to prove Theorem~\ref{thm:stage1}  by assuming that $D_i\sim D$.
 Let \(Q_i\in H^0(X,\mathcal O_X(D))\) be a section defining \(D_i\). By the \(m\)-subgeneral position assumption, the sections \(Q_1,\ldots,Q_q\) have no common zero. Hence they define a morphism
\[
\phi\colon X\longrightarrow\PP^{q-1},\qquad
P\longmapsto[Q_1(P):\cdots:Q_q(P)].
\]
Put \(Y=\phi(X)\subset \PP^{q-1}\). Since \(\phi^*\mathcal O_Y(1)\cong\mathcal O_X(D)\) is ample, no fiber of \(\phi\) contains a curve. Thus \(\phi\) is finite onto \(Y\), and \(\dim Y=n\).

\bigskip Let \(Z_1,\ldots,Z_q\) be the homogeneous coordinates on \(\PP^{q-1}\), and denote by \(H_i\) the restriction of the hyperplane \(Z_i=0\) to \(Y\). Then \(\phi^*H_i= D_i\). For each \(I\subseteq\{1,\ldots,q\}\), we have
$\phi^{-1}\left(\bigcap_{i\in I}\Supp H_i\right)=\bigcap_{i\in I}\Supp D_i.$
Since \(\phi\) is finite and surjective onto \(Y\), we have
\[
r(I)=n-\dim\bigcap_{i\in I}\Supp D_i
=n-\dim\bigcap_{i\in I}\Supp H_i.
\]
In particular, \(H_1,\ldots,H_q\) are in \(m\)-subgeneral position on \(Y\).

\subsection{Filtrations and Hilbert Weights in the Homogeneous Coordinate Ring}  Let  \(Y=\phi(X)\subset \PP^{q-1}\)
 and let \(I_Y\) be the homogeneous ideal of \(Y\) in \(k[Z_1,\ldots,Z_q]\). Following \cite[Section~2]{Ru2009}, we denote the Hilbert function of \(Y\) by \(H_Y\). Thus, for each positive integer \(N\),
\[
H_Y(N)=\dim_k\frac{k[Z_1,\ldots,Z_q]_N}{(I_Y)_N}.
\]
Consider a degree-\(N\) monomial
\[
Z^{\mathbf a}=Z_1^{a_1}\cdots Z_q^{a_q},
\qquad \mathbf a=(a_1,\ldots,a_q)\in\mathbb Z_{\ge0}^q,
\qquad |\mathbf a|=N.
\]
For a weight vector \(\mathbf c=(c_1,\ldots,c_q)\in\mathbb R_{\ge0}^q\), define the \emph{formal weight} of \(Z^{\mathbf a}\) by
\[
\mathrm{wt}_{\mathbf c}(Z^{\mathbf a})
=\mathbf a\cdot\mathbf c=\sum_{i=1}^q a_i c_i.
\]
Denote the residue class of \(Z^{\mathbf a}\) modulo \(I_Y\) by \(\overline{Z^{\mathbf a}}\). For \(t\ge0\), define a decreasing filtration of \(k[Z_1,\ldots,Z_q]_N/(I_Y)_N\) by
\[
\mathcal F_{\mathbf c}^t
=\operatorname{Span}_k\bigl\{\overline{Z^{\mathbf a}}:
|\mathbf a|=N,\ \mathbf a\cdot\mathbf c\ge t\bigr\}.
\]
A basis $B$ of \(k[Z_1,\ldots,Z_q]_N/(I_Y)_N\) is said to be \emph{adapted} to \(\mathcal F_{\mathbf c}^\bullet\) if \(B\cap\mathcal F_{\mathbf c}^t\) is a basis of \(\mathcal F_{\mathbf c}^t\) for every \(t\ge0\).

\bigskip Let \(\mathcal B_N\) denote the collection of all sets of \(H_Y(N)\) distinct degree-\(N\) monomials in \(k[Z_1,\ldots,Z_q]\) whose residue classes modulo \(I_Y\) are linearly independent. Following \cite{Ru2009}, we define the \(N\)-th Hilbert weight of \(Y\) with respect to \(\mathbf c\) by
\begin{equation}\label{S}
S_Y(N,\mathbf c)=\max_{B\in\mathcal B_N}
\sum_{Z^{\mathbf a}\in B}\mathbf a\cdot\mathbf c.
\end{equation}
We call \(S_Y(N,\mathbf c)/(NH_Y(N))\) the normalized Hilbert weight. It is easy to check that,  for  $t\in {\Bbb R}$,
$${S_Y(N,\mathbf c+t\mathbf w)}\le {S_Y(N,\mathbf c)}+{tS_Y(N,\mathbf w)}.$$

\bigskip  To construct an adapted basis of \(k[Z_1,\ldots,Z_q]_N/(I_Y)_N\), order the degree-\(N\) monomials by nonincreasing formal weight, using a fixed lexicographic order among monomials of equal weight. Starting with the empty set, choose monomials inductively. At each step, consider the next monomial in this order. If its residue class modulo \(I_Y\) is linearly independent of the residue classes already chosen, we \emph{retain} it. Otherwise, we \emph{reject} it. Denote the set of retained monomials by \(B_N(\mathbf c)\).  This process of selecting a basis is known as the {\it greedy procedure}.   
For every \(t\geq 0\), the greedy procedure considers all monomials of weight at least \(t\) before considering any monomial of weight less than \(t\). Since every rejected monomial is a linear combination, modulo \(I_Y\), of previously retained monomials, the residue classes of the retained monomials of weight at least \(t\) form a basis of \({\mathcal F}_{{\bf c}}^t\). Consequently,
\[
\#\{Z^{{\bf a}}\in B_N({\bf c}): {\bf a}\cdot {\bf c}\geq t\}
=\dim_k ({\mathcal F}_{{\bf c}}^t).
\]
Hence  \(B_N(\mathbf c)\) is adapted to  the filtration \(\mathcal F_{\mathbf c}^\bullet\), and thus, $\sum_{Z^{{\bf a}}\in B_N({\bf c})}\bf a\cdot {\bf c}$ achieves the maximum in (\ref{S}) (see \cite{Rufil}), i.e.,
\begin{equation}\label{max}
S_Y(N, {\bf c})
=\sum_{Z^{{\bf a}}\in B_N({\bf c})}{\bf a}\cdot {\bf c}
=\int_0^\infty\dim_k ({\mathcal F}_{{\bf c}}^t)\,dt.
\end{equation}

\subsection{The lower bound of the Hilbert weight}
\begin{lemma}\label{lemma2}
For \(\mathbf c=(c_1,\ldots,c_q)\in\mathbb R_{\ge0}^q\) and \(t\ge0\), define
\[
\mathbf c(t)=\bigl((c_1-t)_+,\ldots,(c_q-t)_+\bigr),\qquad I_t=\{i:c_i>t\}.
\]
There exists a constant \(C_0>0\), independent of \(\mathbf c\), \(t_1\), \(t_2\), \(I\), and \(N\), such that whenever \(0\le t_1<t_2\) and \(I_t=I\) (i.e. $I_t$ is independent of $t$) for all \(t\in(t_1,t_2)\), we have
\begin{equation}\label{error}
\frac{n+1}{NH_Y(N)}\bigl(S_Y(N,\mathbf c(t_1))-S_Y(N,\mathbf c(t_2))\bigr)
\ge\left(r(I)-\frac{C_0}{N}\right)(t_2-t_1).
\end{equation}
\end{lemma}
Before proving Lemma~\ref{lemma2}, we give a consequence of \eqref{error}.
\begin{corollary}\label{cor}
For every \(\mathbf c\in\mathbb R_{\ge0}^q\) and every positive integer \(N\), we have
\[
\frac{n+1}{NH_Y(N)}S_Y(N,\mathbf c)\ge
\int_0^{\|\mathbf c\|_\infty}r(I_t)\,dt-\frac{C_0}{N}\|\mathbf c\|_\infty,
\]
where \(\|\mathbf c\|_\infty=\max_{1\le j\le q}c_j\) and \(C_0\) is the constant in Lemma~\ref{lemma2}.
\end{corollary}
\begin{proof}
The assertion is immediate if \(\mathbf c=\mathbf 0\). Otherwise, let \(0=t_0<t_1<\cdots<t_k=\|\mathbf c\|_\infty\) be the distinct positive coordinate values of \(\mathbf c\), together with zero, arranged in increasing order. On each open interval \((t_{j-1},t_j)\), the set \(I_t\) is constant. Denote this set by \(J_j\). By Lemma~\ref{lemma2},
\[
\frac{n+1}{NH_Y(N)}\bigl(S_Y(N,\mathbf c(t_{j-1}))-S_Y(N,\mathbf c(t_j))\bigr)
\ge \left(r(J_j)-\frac{C_0}{N}\right)(t_j-t_{j-1}).
\]
Summing over \(j=1,\ldots,k\) and noting that \(\mathbf c(0)=\mathbf c\), \(\mathbf c(t_k)=\mathbf 0\), and \(S_Y(N,\mathbf 0)=0\), we obtain
\[
\frac{n+1}{NH_Y(N)}S_Y(N,\mathbf c)\ge
\sum_{j=1}^k \left(r(J_j)-\frac{C_0}{N}\right)(t_j-t_{j-1})
=\int_0^{\|\mathbf c\|_\infty}r(I_t)\,dt-\frac{C_0}{N}\|\mathbf c\|_\infty.
\]
\end{proof}
\begin{remark} Let \(J=\{i_0,\ldots,i_n\}\) be a subset of \(\{1,\ldots,q\}\) such that $
Y\cap\bigcap_{j\in J}\{Z_j=0\}=\varnothing.$ 
Then, by the projective dimension theorem, $
r(J')=|J'|$ for every subset \(J'\subseteq J\). Hence, by the monotonicity of \(r\),
$
r(I_t)\geq r(I_t\cap J)=|I_t\cap J|.$
It follows that
\[
\int_0^\infty r(I_t)\,dt
\geq\int_0^\infty |I_t\cap J|\,dt =\sum_{j=0}^{n}c_{i_j}.
\]
Hence Corollary~\ref{cor} gives
\[
\frac{S_Y(N,\mathbf c)}{NH_Y(N)}
\ge\frac1{n+1}\sum_{j=0}^{n}c_{i_j}
-\frac{C_0}{(n+1)N}\|\mathbf c\|_\infty,
\]
which is the statement of Lemma~A.7.2.3 in  \cite{RuBook}. Note that this result is  sufficient to prove Theorem~\ref{thm:stage1} in the case $m=n$ (see \cite{Ru2009}, \cite{EF2} and \cite{RuBook}).
\end{remark}

\begin{proof}[Proof of Lemma~\ref{lemma2}]
 If \(I=\emptyset\), the assertion is immediate. By continuity, we may assume that \(t_1,t_2\) lie strictly inside an interval on which \(I_t=I\).  Then \(c_i(t_2)>0\) precisely for \(i\in I\).
 Denote by ${\bf b}:=\mathbf c(t_2)$. Notice that 
\[
\mathbf c(t_1)={\bf b}+(t_2-t_1)\mathbf 1_I,
\]
where \(\mathbf 1_I\) denotes the indicator vector of \(I\). Evaluating the weight of the basis \(B_N(\mathbf b)\) at \(\mathbf c(t_1)\) and using \eqref{max}, we obtain
\[
{S_Y(N,\mathbf c(t_1))-S_Y(N, {\bf b})}
\ge {(t_2-t_1)}
\sum_{Z^{\mathbf a}\in  B_N({\bf b})}
\sum_{i\in I}a_i.
\]
It therefore suffices to prove that
\begin{equation}\label{eq:mean-I-degree}
\frac1{H_Y(N)}
\sum_{Z^{\mathbf a}\in B_N({\bf b})}
\sum_{i\in I}a_i
\ge \frac{r(I)}{n+1}N-O(1),
\end{equation}
where $O(1)$ is uniform in \(\mathbf b\), \(I\), and \(N\).

 \bigskip Recall that we construct \(B_N(\mathbf b)\) using the following order on the monomials in \(k[Z_1,\ldots,Z_q]\). Define a relation \(\prec_{\mathbf b}\) on the monomials of \(k[Z_1,\ldots,Z_q]\) by declaring \(Z^{\boldsymbol{\alpha}}\prec_{\mathbf b}Z^{\boldsymbol{\gamma}}\) if one of the following holds:
\begin{enumerate}
\item \(|\boldsymbol{\alpha}|<|\boldsymbol{\gamma}|\);
\item \(|\boldsymbol{\alpha}|=|\boldsymbol{\gamma}|\) and
      \(\boldsymbol{\alpha}\cdot\mathbf b>\boldsymbol{\gamma}\cdot\mathbf b\);
\item \(|\boldsymbol{\alpha}|=|\boldsymbol{\gamma}|\), \(\boldsymbol{\alpha}\cdot\mathbf b=\boldsymbol{\gamma}\cdot\mathbf b\),
      and \(\boldsymbol{\alpha}<_{\mathrm{lex}}\boldsymbol{\gamma}\).
\end{enumerate}
In particular, among monomials of equal degree, a monomial of smaller weight is \emph{larger} in the order.  We verify that $\prec_{\mathbf b}$ is a term order (also called a monomial order), i.e. it is a total order on the monomials in \(k[Z_1,\ldots,Z_q]\) that is compatible with multiplication and satisfies the well-ordering property. Indeed, clearly, \(\prec_{\mathbf b}\) is a total order with \(1\) as its least element. Suppose that \(Z^{\boldsymbol{\alpha}}\prec_{\mathbf b}Z^{\boldsymbol{\gamma}}\). For any \(\boldsymbol{\mu}\in\mathbb Z_{\ge0}^q\), adding \(\boldsymbol{\mu}\) to both \(\boldsymbol{\alpha}\) and \(\boldsymbol{\gamma}\) preserves the comparison of total degrees, weights, and lexicographic order. Hence
$Z^{\boldsymbol{\alpha}+\boldsymbol{\mu}}\prec_{\mathbf b}Z^{\boldsymbol{\gamma}+\boldsymbol{\mu}}.$
Moreover, every nonempty set of monomials has a least element, since total degrees are compared first and there are only finitely many monomials of each degree. Thus \(\prec_{\mathbf b}\) is a term order.

\bigskip For any nonzero polynomial \(G\in k[Z_1,\ldots,Z_q]\), write
\(G=\sum_{\nu=1}^{l}c_\nu M_\nu\),
where \(c_\nu\ne0\) and the \(M_\nu\) are distinct monomials arranged in increasing \(\prec_{\mathbf b}\)-order:
\[
M_1\prec_{\mathbf b}M_2\prec_{\mathbf b}\cdots\prec_{\mathbf b}M_l.
\]
We define the leading monomial of \(G\) to be its largest monomial with respect to \(\prec_{\mathbf b}\), namely,
\(\operatorname{LM}_{\prec_{\mathbf b}}(G):=M_l\).
The initial ideal of \(I_Y\) with respect to \(\prec_{\mathbf b}\) is defined by
$\init_{\prec_{\mathbf b}}(I_Y)
=\left\langle
\operatorname{LM}_{\prec_{\mathbf b}}(G):
0\ne G\in I_Y
\right\rangle.$
In particular, \(\init_{\prec_{\mathbf b}}(I_Y)\) is a monomial ideal.  We show that a monomial \(M\) of degree \(N\) is rejected in the construction of \(B_N(\mathbf b)\) if and only if \(M\in\init_{\prec_{\mathbf b}}(I_Y)\).
Suppose first that \(M\) is rejected. Its residue class in \(k[Z_1,\ldots,Z_q]_N/(I_Y)_N\) lies in the span of the residue classes of the previously retained monomials. Thus, for some \(c_\nu\in k\) and monomials \(M_\nu\prec_{\mathbf b}M\) of degree \(N\), we have
\[
G=M-\sum_\nu c_\nu M_\nu\in I_Y.
\]
Since \(M\) is the largest monomial occurring in \(G\), it is the leading monomial of \(G\), and hence \(M\in\init_{\prec_{\mathbf b}}(I_Y)\).
Conversely, suppose that \(M\in\init_{\prec_{\mathbf b}}(I_Y)\). By the definition of the initial ideal, there exists a nonzero polynomial \(G\in I_Y\) whose leading monomial divides \(M\). Since \(I_Y\) is homogeneous and the term order compares total degrees first, we may replace \(G\) by its highest-degree homogeneous component without changing its leading monomial. Multiplying \(G\) by \(M/\operatorname{LM}_{\prec_{\mathbf b}}(G)\) and normalizing the leading coefficient, we obtain a homogeneous relation of degree \(N\) of the form
\[
M-\sum_\nu d_\nu N_\nu\in I_Y,\qquad N_\nu\prec_{\mathbf b}M.
\]
Hence the residue class of \(M\) is a linear combination of the residue classes of preceding monomials. Since these residue classes are spanned by those of the previously retained monomials, \(M\) is rejected.
Thus the retained monomials are precisely the monomials of \(k[Z_1,\ldots,Z_q]\) that do not belong to \(\init_{\prec_{\mathbf b}}(I_Y)\). Their residue classes in each degree form a basis of the corresponding homogeneous component of \(k[Z_1,\ldots,Z_q]/I_Y\). In particular, \(k[Z_1,\ldots,Z_q]/\init_{\prec_{\mathbf b}}(I_Y)\) and \(k[Z_1,\ldots,Z_q]/I_Y\) have the same Hilbert function. Since \(I_Y\) is fixed, only finitely many initial ideals \(\init_{\prec_{\mathbf b}}(I_Y)\) occur as \(\mathbf b\) varies (see \cite[Theorem~1.2]{Sturm}).

\bigskip For each such ideal, we partition the retained monomials into finitely many disjoint families of the form
\[
Z^{\mathbf a_0}\operatorname{Mon}(U),
\]
where \(Z^{\mathbf a_0}\) is a fixed monomial, \(U\subseteq\{Z_1,\ldots,Z_q\}\), and \(\operatorname{Mon}(U)\) denotes the set of all monomials involving only variables in \(U\).
To construct this partition, write
\[
\init_{\prec_{\mathbf b}}(I_Y)
=(Z^{\mathbf d_1},\ldots,Z^{\mathbf d_p}),
\qquad
Z^{\mathbf d_\nu}=Z_1^{d_{\nu,1}}\cdots Z_q^{d_{\nu,q}},
\]
and choose a positive integer \(K_0\) such that \(K_0>d_{\nu,j}\) for all \(1\le\nu\le p\) and \(1\le j\le q\). For each subset \(U\subseteq\{Z_1,\ldots,Z_q\}\), choose an exponent \(a_{0,j}\in\{0,\ldots,K_0-1\}\) for every \(Z_j\notin U\) and set \(a_{0,j}=K_0\) for every \(Z_j\in U\). Thus
\[
Z^{\mathbf a_0}
=\prod_{Z_j\notin U}Z_j^{a_{0,j}}
\prod_{Z_j\in U}Z_j^{K_0}.
\]
The corresponding family is
\[
Z^{\mathbf a_0}\operatorname{Mon}(U)
=\left\{
\prod_{Z_j\notin U}Z_j^{a_{0,j}}
\prod_{Z_j\in U}Z_j^{K_0+\gamma_j}
:\gamma_j\in\mathbb Z_{\ge0}
\right\}.
\]
There are only finitely many choices of \(U\) and \(\mathbf a_0\). Moreover, every monomial \(Z^{\mathbf a}\) belongs to exactly one such family, determined by
\[
U=\{Z_j:a_j\ge K_0\},\qquad
a_{0,j}=\min\{a_j,K_0\},\quad j=1,\ldots,q.
\]
Fix a generator \(Z^{\mathbf d_\nu}\) of \(\init_{\prec_{\mathbf b}}(I_Y)\) and a family \(Z^{\mathbf a_0}\operatorname{Mon}(U)\). Since \(d_{\nu,j}<K_0\) for every \(j\), the generator \(Z^{\mathbf d_\nu}\) divides a monomial in this family precisely when
\[
d_{\nu,j}\le a_{0,j}\qquad\text{for every }Z_j\notin U.
\]
This condition is independent of the exponents \(\gamma_j\) for \(Z_j\in U\). Consequently, each family either lies entirely in \(\init_{\prec_{\mathbf b}}(I_Y)\) or consists entirely of retained monomials. Discarding the former families gives the required partition.

\bigskip Fix one of the remaining families $Z^{\mathbf a_0}\operatorname{Mon}(U)$ and write \(U=U_0\sqcup U_+\), where \(U_+=U\cap\{Z_i:i\in I\}\) and \(U_0=U\cap\{Z_j:j\notin I\}\) consists of the variables of weight zero. We claim that
\begin{equation}\label{eq:free-variable-bounds}
|U|\le n+1,\qquad |U_0|\le n+1-r(I).
\end{equation}
Indeed, no monomial in the variables of \(U\) belongs to \(\init_{\prec_{\mathbf b}}(I_Y)\), since otherwise its product with \(Z^{\mathbf a_0}\) would also belong to this ideal. Thus \(k[U]\) embeds as a graded subalgebra of \(k[Z_1,\ldots,Z_q]/\init_{\prec_{\mathbf b}}(I_Y)\). Comparing Hilbert functions, we obtain \(|U|\le\dim\bigl(k[Z_1,\ldots,Z_q]/I_Y\bigr)=n+1\).
For the second bound, we claim that
\[
k[U_0]\cap\bigl(I_Y+(Z_i:i\in I)\bigr)=\{0\}.
\]
Suppose otherwise. Then there exists a nonzero homogeneous polynomial \(P\in k[U_0]\) such that
\[
P-\sum_{i\in I}Z_iP_i\in I_Y,
\]
where each \(P_i\in k[Z_1,\ldots,Z_q]\) is homogeneous of degree \(\deg P-1\). Since \(P\) involves only variables in \(U_0\), every monomial of \(P\) has weight zero. On the other hand, since \(b_i>0\) for every \(i\in I\), every monomial of the sum has positive weight and therefore precedes all monomials of \(P\). Consequently, the leading monomial of the above relation is the leading monomial of \(P\), which belongs to both \(k[U_0]\subseteq k[U]\) and \(\init_{\prec_{\mathbf b}}(I_Y)\). This contradicts the fact that \(k[U]\cap\init_{\prec_{\mathbf b}}(I_Y)=\{0\}\), proving our claim.
Thus \(k[U_0]\) embeds as a graded subalgebra of \(k[Z_1,\ldots,Z_q]/(I_Y+(Z_i:i\in I))\). Comparing Hilbert functions, we obtain
\[
|U_0|\le\dim\frac{k[Z_1,\ldots,Z_q]}{I_Y+(Z_i:i\in I)}
=n+1-r(I),
\]
where the last equality follows from \(\dim\bigcap_{i\in I}\Supp H_i=n-r(I)\). This proves \eqref{eq:free-variable-bounds}.

\bigskip Consider a family \(Z^{\mathbf a_0}\operatorname{Mon}(U)\) with \(|U|=n+1\), and write \(U=\{u_1,\ldots,u_{n+1}\}\). By \eqref{eq:free-variable-bounds}, we have
\(|U_+|=n+1-|U_0|\ge r(I)\).
For \(N\ge|\mathbf a_0|\), the degree-\(N\) monomials in this family are of the form
\[
Z^{\mathbf a}=Z^{\mathbf a_0}u_1^{\gamma_1}\cdots u_{n+1}^{\gamma_{n+1}},
\qquad \boldsymbol{\gamma}\in\mathbb Z_{\ge0}^{n+1},\quad
|\boldsymbol{\gamma}|=N-|\mathbf a_0|.
\]
By symmetry and \(\sum_{j=1}^{n+1}\gamma_j=N-|\mathbf a_0|\), it follows that, for each \(j=1,\ldots,n+1\),
\[
\sum_{\substack{\boldsymbol{\gamma}\in\mathbb Z_{\ge0}^{n+1}\\
|\boldsymbol{\gamma}|=N-|\mathbf a_0|}}\gamma_j
=\frac{N-|\mathbf a_0|}{n+1}\cdot
\#\{\text{degree-\(N\) monomials in this family}\}.
\]
On the other hand, writing \(\mathbf a_0=(a_{0,1},\ldots,a_{0,q})\), we have
\[
\sum_{i\in I}a_i
=\sum_{i\in I}a_{0,i}+\sum_{j:u_j\in U_+}\gamma_j.
\]
Consequently,
\[
\begin{aligned}
\sum_{\substack{Z^{\mathbf a}\in Z^{\mathbf a_0}\operatorname{Mon}(U)\\
|\mathbf a|=N}}\sum_{i\in I}a_i
&=\sum_{\substack{\boldsymbol{\gamma}\in\mathbb Z_{\ge0}^{n+1}\\
|\boldsymbol{\gamma}|=N-|\mathbf a_0|}}
\left(\sum_{i\in I}a_{0,i}+\sum_{j:u_j\in U_+}\gamma_j\right)\\
&=\left(\sum_{i\in I}a_{0,i}
+\frac{|U_+|}{n+1}(N-|\mathbf a_0|)\right)
\cdot\#\{\text{degree-\(N\) monomials in this family}\}\\
&\ge\frac{r(I)}{n+1}(N-|\mathbf a_0|)
\cdot\#\{\text{degree-\(N\) monomials in this family}\},
\end{aligned}
\]
where we have used \(\sum_{i\in I}a_{0,i}\ge0\) and \(|U_+|\ge r(I)\).
For a family with \(1\le|U|\le n\), the number of degree-\(N\) monomials is \(O(N^{|U|-1})=O(N^{n-1})\). A family with \(U=\emptyset\) consists of the single monomial \(Z^{\mathbf a_0}\) and hence contributes nothing for sufficiently large \(N\). Since there are only finitely many families, those with \(|U|\le n\) contain altogether \(O(N^{n-1})\) monomials of degree \(N\). Thus the families with \(|U|=n+1\) contain \(H_Y(N)-O(N^{n-1})\) such monomials.

\bigskip Since there are only finitely many families, we may choose a constant \(C_{\mathbf b}\ge0\) such that
\[
\frac{r(I)}{n+1}|\mathbf a_0|\le C_{\mathbf b}
\]
for every family with \(|U|=n+1\). Since only finitely many initial ideals \(\init_{\prec_{\mathbf b}}(I_Y)\) occur as \(\mathbf b\) varies, we may fix one such finite decomposition for each initial ideal. Consequently, both the number of families and the degrees of their fixed monomial factors are uniformly bounded. Since there are also only finitely many subsets \(I\), all the implied constants in the preceding estimates can be chosen independently of \(\mathbf b\) and \(I\). In particular, the constant \(C_{\mathbf b}\) may be replaced by a constant \(C\) independent of \(\mathbf b\) and \(I\). Then
\[
\begin{aligned}
\sum_{Z^{\mathbf a}\in B_N(\mathbf b)}
\sum_{i\in I}a_i
&\ge\left(\frac{r(I)}{n+1}N-C\right)
\bigl(H_Y(N)-O(N^{n-1})\bigr)\\
&\ge\frac{r(I)}{n+1}NH_Y(N)
-CH_Y(N)-O(N^n).
\end{aligned}
\]
Dividing by \(H_Y(N)\asymp N^n\), we conclude that
\[
\frac1{H_Y(N)}
\sum_{Z^{\mathbf a}\in B_N(\mathbf b)}
\sum_{i\in I}a_i
\ge\frac{r(I)}{n+1}N-O(1).
\]
Enlarging the implied constant if necessary handles the finitely many remaining positive integers \(N\). This proves \eqref{eq:mean-I-degree} and completes the proof.
\end{proof}

\subsection{The key Proposition}
Put \(h=m-n\). For \(\mathbf c\in\mathbb R_{\ge0}^q\), define \(I(\mathbf c)=\{i:c_i>0\}\) and set $\mathcal A=\{\mathbf c\in\mathbb R_{\ge0}^q:\bigcap_{i\in I(\mathbf c)}\Supp H_i\ne\varnothing\}$, $\mathcal D=\{\mathbf c\in\mathbb R_{\ge0}^q:|I(\mathbf c)|\le n+1+2h\}.$
We call a vector \(\mathbf u=(u_1,\ldots,u_q)\) \emph{admissible} if \(\mathbf u\in\mathcal A\).  From (\ref{eq:subgeneral}), 
for every admissible $\mathbf u\in \mathcal A$, the subgeneral position hypothesis yields
$|I(\mathbf u)|\le r(I(\mathbf u))+h.$  In particular, \(\mathcal A\subseteq\mathcal D\).
\begin{proposition}[key proposition]\label{key}
For every \(\eta>0\) and all sufficiently large integers \(N\), there exist constants \(b\ge0\) and \(w_1,\ldots,w_q\in[0,1]\), independent of \(\mathbf u\), such that
\begin{equation}\label{weight-budget}
\sum_{i=1}^q w_i+(n+1)b=2h+\eta
\end{equation}
and, for every admissible weight vector \(\mathbf u\in\mathcal A\),
\begin{equation}\label{P1}
\sum_{i=1}^q u_i\le(1+b)(n+1)\frac{S_Y(N,\mathbf u)}{NH_Y(N)}+\sum_{i=1}^q w_i u_i.
\end{equation}
\end{proposition}

\begin{proof}We use the notation \(S_Y(N,\mathbf c)\) from \eqref{max}. Set \(C:=1+(2h+\eta/2)/(n+1)\) and choose \(N>1\) sufficiently large that
\begin{equation}\label{parameter}
\frac{2CC_0}{N}<\frac{\eta}{2},\qquad
q^{1/N}(2h+\eta/2)<2h+\eta.
\end{equation}
Choose the largest \(\rho\in[0,C]\) such that
\begin{equation}\label{r2}
\sum_{i=1}^q c_i\le \rho(n+1)\frac{S_Y(N,\mathbf c)}{NH_Y(N)}
+(n+1)(C-\rho)\|\mathbf c\|_N
\qquad\text{for all }\mathbf c\in\mathcal D,
\end{equation}
where \(\|\mathbf c\|_N=\left(\sum_{i=1}^q |c_i|^N\right)^{1/N}\).
Such a \(\rho\) exists since, for every \(\mathbf c\in\mathcal D\),
\[
\sum_{i=1}^q c_i\le(n+1+2h)\|\mathbf c\|_N
\le(n+1)C\|\mathbf c\|_N.
\]
If \(\rho=C\), the proposition follows by taking \(w_i=0\) for all \(i\)
and \(b=(2h+\eta)/(n+1)\). We may therefore assume that \(\rho<C\).
By homogeneity and the compactness of
\(\{\mathbf c\in\mathcal D:\|\mathbf c\|_N=1\}\),
the maximality of \(\rho\) implies that equality holds in \eqref{r2}
at some \(\mathbf c^*\in\mathcal D\) with \(\|\mathbf c^*\|_N=1\).
 Set
\[
w_i:=(n+1)(C-\rho)(c_i^*)^{N-1},
\qquad i=1,\ldots,q.
\]
Since \(0\le c_i^*\le1\), H\"older's inequality gives
\begin{equation}\label{r3}
(n+1)(C-\rho)\le\sum_{i=1}^q w_i
\le q^{1/N}(n+1)(C-\rho).
\end{equation} For any \(\mathbf v\in\mathbb R^q\) such that
\(\mathbf c^*+t\mathbf v\in\mathcal D\) for all sufficiently small
\(t>0\), applying \eqref{r2} at \(\mathbf c^*+t\mathbf v\),
subtracting the equality at \(\mathbf c^*\), and dividing by \(t\),
we obtain
\begin{equation}\label{variation}
\sum_{i=1}^q(1-w_i)v_i
\le \frac{\rho(n+1)}{NH_Y(N)}\frac{S_Y(N,\mathbf c^*+t\mathbf v)-S_Y(N,\mathbf c^*)}{t}+o(1),
\end{equation}
where we have used
\[
\left.\frac{d}{dt}\|\mathbf c^*+t\mathbf v\|_N\right|_{t=0}
=\sum_{i=1}^q(c_i^*)^{N-1}v_i.
\]

Let \(I^*=I(\mathbf c^*)\) and \(r^*=r(I^*)\).
Taking \(\mathbf v=-\mathbf e_i\) in \eqref{variation} for
\(i\in I^*\) and using the coordinatewise monotonicity of \(\frac{S_Y(N,\cdot)}{NH_Y(N)}\),
we obtain \(w_i\le1\) by letting \(t\to0^+\).
Since \(w_i=0\) for \(i\notin I^*\), we have \(0\le w_i\le1\)
for all \(i\).
Taking \(\mathbf v=-\mathbf 1_{I^*}\) in \eqref{variation},
applying Lemma~\ref{lemma2}, and letting \(t\to0^+\), we obtain
\[
\rho r^*+\sum_{i=1}^q w_i\le |I^*|+\frac{\rho C_0}{N}.
\]
Combining this with \eqref{r3} gives
\begin{equation}\label{r4}
(\rho-1)(n+1-r^*)
\ge 2h+\frac{\eta}{2}-(|I^*|-r^*)-\frac{\rho C_0}{N}.
\end{equation}
Notice that  \(|I^*|-r^*\le2h\) for \(\mathbf c^*\in\mathcal D\). Indeed, if the intersection indexed by \(I^*\) is nonempty, the subgeneral position condition gives
$
|I^*|-r^*\leq h.$ If that intersection is empty, then \(r^*=n+1\). Since \(\bf c^*\in\mathcal D\),
$
|I^*|\leq n+1+2h,$
and hence
$
|I^*|-r^*\leq 2h.$ Since \(\rho\leq C\), condition (\ref{parameter}) then ensures that the right-hand side of (\ref{r4}) is strictly positive. Thus \(\rho>1\) and
\(r^*<n+1\), so \(\mathbf c^*\in\mathcal A\).
The subgeneral position assumption now gives \(|I^*|-r^*\le h\).
Substituting this into \eqref{r4} and using \eqref{parameter},
we obtain
\begin{equation}\label{r5}
(\rho-1)(n+1-r^*)>h+\frac{\rho C_0}{N}.
\end{equation}

We claim that
\begin{equation}\label{r6}
\sum_{i=1}^q(1-w_i)u_i\le \rho(n+1)\frac{S_Y(N,\mathbf u)}{NH_Y(N)}
\qquad\text{for all }\mathbf u\in\mathcal A.
\end{equation}
Suppose otherwise.  Among all \(\mathbf u\in\mathcal A\) for which \eqref{r6} fails, choose one with \(|I(\mathbf u)|\) minimal. Put \(I=I(\mathbf u)\) and \(t=\min_{i\in I}u_i\). Since \(\mathbf u(t)\) is admissible and has strictly smaller support, \eqref{r6} holds for \(\mathbf u(t)\). Subtracting this inequality from the strict reverse inequality at \(\mathbf u\) and applying Lemma~\ref{lemma2}, we obtain
\[
\begin{aligned}
t|I|
&\ge t\sum_{i\in I}(1-w_i)
>\frac{\rho(n+1)}{NH_Y(N)}\bigl(S_Y(N,\mathbf u)-S_Y(N,\mathbf u(t))\bigr)
\ge \rho t\left(r(I)-\frac{C_0}{N}\right).
\end{aligned}
\]
Since \(|I|\le r(I)+h\), it follows from \eqref{r5} that
\[
(\rho-1)r(I)<h+\frac{\rho C_0}{N}
<(\rho-1)(n+1-r^*).
\]
Hence \(r^*+r(I)<n+1\), and therefore
\[
|I^*\cup I|\le r^*+r(I)+2h<n+1+2h.
\]
Thus \(\mathbf c^*+\tau\mathbf u\in\mathcal D\) for every
\(\tau>0\).  Taking \(\mathbf v=\mathbf u\) and $t=\tau$ in \eqref{variation} gives
$$\sum_{i=1}^q (1-w_i)u_i \leq {\rho(n + 1) \over N H_Y (N )}{ S_Y (N, {\bf c}^* + \tau {\bf u})-S_Y (N, {\bf c}^*) \over \tau} + o(1).$$
By subadditivity,
\[
{S_Y(N,\mathbf c^*+\tau\mathbf u)}
\le {S_Y(N,\mathbf c^*)}+\tau {S_Y(N,\mathbf u)}.
\]  Consequently
\[\sum_{i=1}^q (1-w_i)u_i
\leq \rho(n+1)\frac{S_Y(N,\mathbf u)}{NH_Y(N)} +o(1).
\]
 By  letting \(\tau\to0^+\), we conclude that (\ref{r6}) holds for the chosen vector ${\bf u}$, contradicting its choice.  This proves the claim.

\bigskip Finally, by \eqref{r3} and \eqref{parameter},
\[
\sum_{i=1}^q w_i+(n+1)(\rho-1)
\le q^{1/N}(n+1)(C-1)<2h+\eta.
\]
Setting $b:=\frac1{n+1}\left(2h+\eta-\sum_{i=1}^q w_i\right),$
we have \(b>\rho-1>0\). Thus \eqref{weight-budget} holds,
and \eqref{P1} follows immediately from \eqref{r6} and  the nonnegativity of \(S_Y(N,\mathbf u)\).
\end{proof}
\begin{remark}
This proposition should be compared with Lemma~4.4 in \cite{RuWang}. In the hyperplane case with \(X=\mathbb P^n\), that lemma gives \(\sum_{i=1}^q w_i+(n+1)b=2h\) and $|I|-r(I)\le\sum_{i\in I}w_i+br(I)$
for each \(I\) with \(\bigcap_{i\in I}\Supp H_i\ne\emptyset\).
\end{remark}

\section{Proof of theorem \ref{thm:stage1}}
To prove Theorem \ref{thm:stage1},
We recall Cartan’s general Second Main Theorem and Schmidt’s Subspace Theorem.

\begin{theorem}[Cartan's general Second Main Theorem, see \cite{Vojta97},\cite{Ru97} or {\cite[Theorem~A.5.1.3]{RuBook}}]\label{cartanbasis}
Let \(f\colon\CC\to\PP^n(\CC)\) be a linearly nondegenerate holomorphic curve, and let \(D_1,\ldots,D_q\) be hyperplanes in \(\PP^n(\CC)\) defined by linear forms \(F_1,\ldots,F_q\). Let \(\mathcal B\) denote the collection of all subsets \(B\subseteq\{1,\ldots,q\}\) such that \(\{F_i:i\in B\}\) are linearly independent. Then, for every \(\epsilon>0\),
\begin{equation}\label{cartanW}
\begin{aligned}
&\int_0^{2\pi}\max_{B\in\mathcal B}\sum_{i\in B}
\lambda_{D_i}\bigl(f(re^{i\theta})\bigr)\,\frac {d\theta}{2\pi}
\le_{\mathrm{exc}}(n+1)T_f(r)
+\frac{n(n+1)}2\bigl(\log T_f(r)+(1+\epsilon)\log^+\log T_f(r)\bigr).
\end{aligned}
\end{equation}
\end{theorem}

\begin{theorem}[Schmidt's Subspace Theorem, see {\cite[Theorem~B.5.1.3]{RuBook}}]
Let \(K\) be a number field, let \(S\subseteq M_K\) be a finite set of places, and let \(D_1,\ldots,D_q\) be hyperplanes in \(\mathbb P^n(K)\) defined by linear forms \(F_1,\ldots,F_q\). Let \(\mathcal B\) denote the collection of all subsets \(B\subseteq\{1,\ldots,q\}\) such that \(\{F_i:i\in B\}\) are linearly independent. Then, for every \(\epsilon>0\),
\[
\sum_{v\in S}\max_{B\in\mathcal B}\sum_{i\in B}\lambda_{D_i,v}(P)
\le (n+1+\epsilon)h(P)+O(1)
\]
holds for all \(P\in\mathbb P^n(K)\) outside a finite union of proper linear subspaces.
\end{theorem}

We use the notation of Section~2.1. Fix \(0<\eta<\epsilon\) and choose \(N\) sufficiently large that Proposition~\ref{key} holds. Let \(b,w_1,\ldots,w_q\) be the constants given by that proposition.

\bigskip Recall that $D_j\sim D$ for $j=1, \dots, q$, where $D$ is very ample. Following \cite[Section~3]{Ru2009}, put \(n_N=H_Y(N)-1\) and enumerate the degree-\(N\) monomials \(Z^{\mathbf a_i}\) so that the residue classes of \(Z^{\mathbf a_0},\ldots,Z^{\mathbf a_{n_N}}\) form a basis of \(k[Z_1,\ldots,Z_q]_N/(I_Y)_N\). Since \(Y=\phi(X)\), the linear map
\[
k[Z_1,\ldots,Z_q]_N\longrightarrow H^0(X,\mathcal O_X(ND)),
\qquad G\longmapsto G(Q_1,\ldots,Q_q)
\]
has kernel \((I_Y)_N\). Hence it induces an isomorphism between
\(k[Z_1,\ldots,Z_q]_N/(I_Y)_N\) and the subspace of
\(H^0(X,\mathcal O_X(ND))\) spanned by the sections
\[
Q^{\mathbf a_i}=Q_1^{a_{i,1}}\cdots Q_q^{a_{i,q}}.
\]
Since this subspace contains \(Q_1^N,\ldots,Q_q^N\), it is base point free. Hence the chosen basis defines a morphism
\[
\Psi_N\colon X\longrightarrow\PP^{n_N},\qquad
P\longmapsto[Q^{\mathbf a_0}(P):\cdots:Q^{\mathbf a_{n_N}}(P)].
\]
By construction, \(\Psi_N(X)\) is linearly nondegenerate and
\(\Psi_N^*\mathcal O_{\PP^{n_N}}(1)\cong\mathcal O_X(ND)\).
For each \(i\), let \(L_i\) be the linear form determined by
$
Q^{\mathbf a_i}=L_i(Q^{\mathbf a_0},\ldots,Q^{\mathbf a_{n_N}}).$
Then
\[
\Psi_N^*\{L_i=0\}=\sum_{j=1}^q a_{i,j} D_j.
\]
In what follows, the maximum over \(J\) is taken over all subsets of indices for which the corresponding linear forms \(L_i\), \(i\in J\), are linearly independent.

\begin{proof}[Proof of the analytic part of Theorem~\ref{thm:stage1}]
Let \(F=\Psi_N\circ f\). Since \(f\) has Zariski dense image and \(\Psi_N(X)\) is linearly nondegenerate, so is \(F\). Moreover,
\[
T_F(r)=NT_{f,D}(r)+O(1).
\]

For \(P\in X\setminus\bigcup_{j=1}^q\Supp D_j\), put
\[
u_j(P)=\max\{\lambda_{D_j}(P)-C_1,0\},\qquad
\mathbf u(P)=(u_1(P),\ldots,u_q(P)).
\]
By compactness, \(C_1\) can be chosen sufficiently large that \(\mathbf u(P)\in\mathcal A\) for every such \(P\). Moreover, since each \(\lambda_{D_j}\) is bounded below, we have \(u_j(P)=\lambda_{D_j}(P)+O(1)\).
By functoriality and additivity of Weil functions,
\[
\lambda_{L_i}(\Psi_N(P))
=\sum_{j=1}^q a_{i,j}\lambda_{D_j}(P)+O(1)
=\mathbf a_i\cdot\mathbf u(P)+O(1).
\]
Since \(\mathbf u(P)\in\mathbb R_{\ge0}^q\), all monomial weights are nonnegative. Moreover, every linearly independent family of degree-\(N\) monomial residue classes modulo
\(I_Y\) can be extended to a basis of such classes. Thus the maximum over linearly independent families
agrees with the Hilbert weight.
\begin{equation}\label{main1}
S_Y(N,\mathbf u(P))
=\max_J\sum_{i\in J}\mathbf a_i\cdot\mathbf u(P)
=\max_J\sum_{i\in J}\lambda_{L_i}(\Psi_N(P))+O(1).
\end{equation}
Applying Proposition~\ref{key} to \(\mathbf u(P)\) and using \eqref{main1}, we obtain
\begin{equation}\label{main2}
\sum_{j=1}^q(1-w_j)\lambda_{D_j}(P)
\le\frac{(1+b)(n+1)}{NH_Y(N)}
\max_J\sum_{i\in J}\lambda_{L_i}(\Psi_N(P))+O(1).
\end{equation}

Applying Theorem~\ref{cartanbasis} to \(F\), we obtain
\[
\begin{aligned}
\frac1{2\pi}\int_0^{2\pi}\max_J\sum_{i\in J}
\lambda_{L_i}\bigl(F(re^{i\theta})\bigr)\,d\theta
&\le_{\mathrm{exc}}(n_N+1)T_F(r)+o(T_F(r))\\
&=NH_Y(N)T_{f,D}(r)+o(T_{f,D}(r)).
\end{aligned}
\]
Hence, averaging \eqref{main2} over \(|z|=r\) with \(P=f(z)\), we obtain
\[
\sum_{j=1}^q(1-w_j)m_f(r, D_j)
\le_{\mathrm{exc}}(1+b)(n+1)T_{f,D}(r)+o(T_{f,D}(r)).
\]
Since \(D_j\sim D\), the First Main Theorem gives
\(m_f(r, D_j)\le T_{f,D}(r)+O(1)\).
It follows from \eqref{weight-budget} that
\[
\begin{aligned}
\sum_{j=1}^q m_f(r, D_j)
&\le_{\mathrm{exc}}\left((1+b)(n+1)+\sum_{j=1}^q w_j\right)
T_{f,D}(r)+o(T_{f,D}(r))\\
&=(2m-n+1+\eta)T_{f,D}(r)+o(T_{f,D}(r)),
\end{aligned}
\]
which completes the proof.
\end{proof}

\begin{proof}[Proof of the arithmetic part of Theorem~\ref{thm:stage1}]
Applying the same argument as in \eqref{main2} at each place \(v\in S\) and summing over \(S\), we obtain
\[
\sum_{j=1}^q(1-w_j)\sum_{v\in S}\lambda_{D_j,v}(P)
\le\frac{(1+b)(n+1)}{NH_Y(N)}
\sum_{v\in S}\max_J\sum_{i\in J}\lambda_{L_i,v}(\Psi_N(P))+O(1).
\]
Since \(\Psi_N(X)\) is linearly nondegenerate and \(h(\Psi_N(P))=Nh_D(P)+O(1)\), Schmidt's Subspace Theorem gives, for every \(\delta>0\),
\[
\sum_{v\in S}\max_J\sum_{i\in J}\lambda_{L_i,v}(\Psi_N(P))
\le(1+\delta)NH_Y(N)h_D(P)+O(1)
\]
outside a proper Zariski closed subset of \(X\). As in the analytic case, using \eqref{weight-budget} and
\(\sum_{v\in S}\lambda_{D_j,v}(P)\le h_D(P)+O(1)\), we obtain
\[
\sum_{j=1}^q\sum_{v\in S}\lambda_{D_j,v}(P)
\le\bigl(2m-n+1+\eta+\delta(1+b)(n+1)\bigr)h_D(P)+O(1).
\]
Choosing \(\delta>0\) sufficiently small that \(\eta+\delta(1+b)(n+1)<\epsilon\) and returning to the original divisors completes the proof.
\end{proof}

Although we don't give the detailed proof of Theorem \ref{thm:stage3}, we make some remarks about the proof.  The main point is to construct effective divisors \(F_j\sim dA\) which remain in \(m\)-subgeneral position and satisfy, for arbitrarily small \(\delta>0\),
\[
\frac1d\lambda_{F_j}
\geq
(\epsilon_{Y_j}(A)-\delta)\lambda_{Y_j}
+O(1).
\]  Theorem   \ref{thm:stage1} then yields the desired result by choosing \(\delta\) sufficiently small.  The details were given by Heier-Levin \cite{HeierLevin1}.  The required construction of divisors through blow-ups, preserving subgeneral position, is developed in Section 3 of \cite{HeRu}. 

\section*{AI methodology}
During the preparation of this manuscript, the authors used OpenAI’s ChatGPT to improve the exposition, explore alternative proof strategies, and assist in checking and refining mathematical arguments. All mathematical claims and proofs were independently examined and verified by the authors, who take full responsibility for the originality, accuracy, and correctness of the manuscript.

\end{document}